\documentclass[11pt,a4paper,oneside,notitlepage]{report}
\usepackage[margin=28mm,top=24mm,bottom=25mm]{geometry}
\usepackage{amsmath,amssymb,amsthm}
\usepackage{microtype}
\usepackage{titlesec,needspace}
\renewcommand{\thesection}{\arabic{section}}
\usepackage{xcolor,refcount}
\usepackage{tikz}
\usepackage{float}
\usepackage{caption}
\usepackage[hidelinks]{hyperref}
\hypersetup{pdftitle={Strong and weak induced Ramsey numbers},pdfauthor={Maria Axenovich},
  pdfkeywords={induced Ramsey number, weak induced Ramsey number, graph blow-up, one-sided regularity}}
\titleformat{\chapter}[display]{\normalfont\bfseries}
  {\large Chapter \thechapter}{4pt}{\LARGE}
\titlespacing*{\chapter}{0pt}{0pt}{14pt}
\titleformat{\section}{\normalfont\large\bfseries}{\thesection}{.65em}{}
\titlespacing*{\section}{0pt}{2.8ex plus .6ex minus .3ex}{1.2ex}
\newtheorem{theorem}{Theorem}
\newtheorem{lemma}[theorem]{Lemma}

\newcommand{\IW}{\IR_{\mathrm w}}

\newcommand{\ramseyto}[1]{%
  \mathrel{\vphantom{\longrightarrow}%
    \smash{\overset{%
      \raisebox{-.35ex}[0pt][0pt]{$\scriptstyle\mathrm{#1}$}%
    }{\longrightarrow}}}%
}
\newcommand{\weakto}{\ramseyto{w}}
\newcommand{\indto}{\ramseyto{ind}}

\newcommand{\F}{\mathcal F}
\newcommand{\G}{\mathcal G}

\newcommand{\red}{\text{red}}

\DeclareMathOperator{\IR}{IR}
\DeclareMathOperator{\RR}{R}

\title{Strong and weak induced Ramsey numbers}
\author{Maria Axenovich\\[3pt]
  {\small Institute of Algebra and Geometry}\\
  {\small Karlsruhe Institute of Technology (KIT), Karlsruhe, Germany}}
\date{\today}

\makeatletter
\newcounter{ramseycitation}
\newcommand{\ramsey@recordcitation}[1]{%
  \stepcounter{ramseycitation}%
  \leavevmode
  \raisebox{.65\baselineskip}[0pt][0pt]{%
    \hypertarget{cite-use-\arabic{ramseycitation}}{}}%
  \label{ramsey-citation-\arabic{ramseycitation}}%
  \begingroup
    \@for\ramsey@key:=#1\do{%
      \edef\ramsey@key{\expandafter\@firstofone\ramsey@key\@empty}%
      \@ifundefined{ramsey@ids@\ramsey@key}
        {\let\ramsey@previous\@empty}
        {\edef\ramsey@previous{\csname ramsey@ids@\ramsey@key\endcsname,}}%
      \expandafter\xdef\csname ramsey@ids@\ramsey@key\endcsname{%
        \ramsey@previous\arabic{ramseycitation}}%
    }%
  \endgroup
}
\AtBeginDocument{%
  \let\ramsey@original@citex\@citex
  \def\@citex[#1]#2{%
    \ramsey@recordcitation{#2}%
    \ramsey@original@citex[#1]{#2}%
  }%
}
\makeatother

\newcommand{\RamseyFigureSetup}{%
\captionsetup{font=small,labelfont=bf,labelsep=period,skip=6pt}
\definecolor{graphink}{HTML}{283A49}
\definecolor{graphedge}{HTML}{84929D}
\definecolor{graphtint}{HTML}{ECF0F3}
\definecolor{graphfocus}{HTML}{007768}
\definecolor{graphwash}{HTML}{DBF2EB}
\tikzset{
  Ramsey graph/.style={x=1mm,y=1mm,line cap=round,line join=round,
    every node/.style={inner sep=0pt,text=graphink,font=\normalsize}},
  vertex/.style={circle,fill=graphink,draw=white,line width={.55pt/3},
    minimum size={3.6mm/3}},
  selected vertex/.style={vertex,fill=white,draw=graphfocus,
    minimum size={4.45mm/3},line width={.6pt/3},
    path picture={\fill[graphfocus] (path picture bounding box.center)
      circle[radius={1.45mm/3}];}},
  block label/.style={font=\sffamily\small,text=graphink}
}%
}

\begin{document}
\maketitle

\begin{abstract}
For a graph $H$, we consider $\RR(H)$, $\IR(H)$, and $\IW(H)$, the
classical graph Ramsey number, the induced Ramsey number, and the
weak induced Ramsey number for $H$, respectively. These numbers
correspond to the smallest number of vertices in a graph for which
every red--blue edge coloring yields a monochromatic copy of $H$,
an induced monochromatic copy of $H$, or a monochromatic copy of
$H$ induced in its color class, respectively. These Ramsey numbers
satisfy $\RR(H)\leq\IW(H)\leq\IR(H)$.

How much do these three Ramsey numbers differ?
A result of Fox and Sudakov  implies that
$\max\IW(H)/\RR(H)$ tends to infinity with $k$, where the maximum
is taken over all $k$-vertex graphs $H$. We know of no earlier
result showing that the corresponding maximum of $\IR(H)/\IW(H)$
exceeds $1$ for infinitely many $k$. We prove that for some absolute
constant $c>0$ and every integer $k\ge2$,
\[
 \max_{|V(H)|=k}\frac{\IR(H)}{\IW(H)}\ge c(\log k)^{0.27}
 \qquad\text{and}\qquad
 \max_{|V(H)|=k}\frac{\IW(H)}{\RR(H)}\ge c\,\frac{k}{(\log k)^2}.
\]
Both bounds hold even when the maxima are taken only over connected
bipartite graphs.

For any graph $H$ on $k$ vertices, an easy argument shows that
$\RR(H)\leq 2^{2k}$. Erd\H{o}s conjectured in 1975 that
$\IR(H)\leq 2^{Ck}$ as well, for some absolute constant $C$.
The initial doubly exponential bound was improved over the years
until the conjecture was proved in 2025 by Arag\~ao, Campos, Dahia,
Filipe, and Marciano, whose proof gives $\IR(H)\leq 2^{900k}$.
We give a short proof that $\IR(H)<2^{25k}$ and a second proof
giving the sharper bound
\[
 \IR(H)\leq 361^k<2^{8.496k}.
\]

\medskip\noindent\textit{Keywords.} Induced Ramsey number, weak induced
Ramsey number, monochromatic subgraphs
\end{abstract}

\section{Declaration of AI use in the proofs}
In response to a question of the author, ChatGPT~6.2 Astra Ultra
obtained the original results, drawing on the Sauer--Shelah lemma
and work of Dudek, Frankl and R\"odl~\cite{DFR} and of
Nenadov~\cite{Nenadov}. The author revised the proofs for clarity
in several iterations with ChatGPT~6.3. The proofs in
Sections~\ref{sec:short-proof} and~\ref{sec:IR} and the improved
constant in Theorem~\ref{thm:IR} arose in subsequent AI-assisted
revisions.

\section{Introduction and main results}\label{intro}

The classical graph \emph{Ramsey number} $\RR(H)$ for a graph $H$ is
the smallest integer $n$ such that any edge coloring of a complete
graph on $n$ vertices in red and blue contains a subgraph isomorphic
to $H$ with all of its edges red or all of its edges blue. We say
that a subgraph with all red edges is a \emph{red subgraph} and,
more generally, that a subgraph with all edges of one color is a
\emph{monochromatic subgraph}. Determining Ramsey numbers for graphs
is a central problem in extremal graph theory, with deep connections
to other areas of mathematics.

The notion of induced Ramsey numbers concerns induced monochromatic
subgraphs. Here, a graph $H$ is an \emph{induced subgraph} of a
graph $G$ if $V(H)\subseteq V(G)$ and any two vertices $x,y\in V(H)$
form an edge in $H$ if and only if they form an edge in $G$. Recall
that $H$ is an ordinary \emph{subgraph} of $G$ if $V(H)\subseteq V(G)$
and every edge of $H$ is an edge of $G$.

Let $H_1$ and $H_2$ be two graphs. We write $G\indto(H_1,H_2)$ if
for any coloring of $E(G)$ in red and blue there is an induced
subgraph of $G$ isomorphic to $H_1$ that is red or an induced
subgraph of $G$ isomorphic to $H_2$ that is blue. For a color $c$,
let $G_c$ be the spanning subgraph of $G$ consisting of all edges
of color $c$. We write $G\weakto(H_1,H_2)$ if for any coloring of
$E(G)$ in red and blue there is a red subgraph isomorphic to $H_1$
that is induced in the red spanning subgraph, i.e., in its color
class, or a blue subgraph isomorphic to $H_2$ that is induced in
its color class. For example, if $H=K_4^-$ is a complete graph on $4$ vertices with one edge missing and $P_3$ is a path on 3 vertices, we have that $H\weakto (P_3,P_3)$, but $H\not\indto (P_3,P_3)$.

The \emph{induced Ramsey number} (we also say \emph{strong induced
Ramsey number}) $\IR(H_1,H_2)$ is the smallest integer $n$ such that
there is an $n$-vertex graph $G$ with $G\indto(H_1,H_2)$.
The \emph{weak induced Ramsey number} $\IW(H_1,H_2)$ is the smallest
integer $n$ such that there is an $n$-vertex graph $G$ with
$G\weakto(H_1,H_2)$. For a graph $H$, we write
$\IR(H)=\IR(H,H)$ and $\IW(H)=\IW(H,H)$.

The existence of $\RR(H)$ for any finite graph $H$ was shown by
Ramsey~\cite{R}. Deuber~\cite{Deuber}, Erd\H{o}s, Hajnal, and
P\'osa~\cite{EHP}, and R\"odl~\cite{Rodl} independently proved in
the 1970s that $\IR(H)$ is also finite for every finite graph $H$.
The Erd\H{o}s--Szekeres upper bound for cliques~\cite{ES} gives
$\RR(H)\leq\RR(K_k)\leq 2^{2k}$ for any $k$-vertex graph $H$.
Erd\H{o}s asked in 1975 whether an exponential upper bound also
holds for $\IR(H)$ and stated the conjecture that
$\IR(H)\leq 2^{Ck}$, for an absolute constant $C$, explicitly
in 1984~\cite{Erdos75,Erdos84}.

The initial doubly exponential upper bound was improved over the
years. This includes, among others, the work of Kohayakawa,
Pr\"omel, and R\"odl~\cite{KPR}, Fox and Sudakov~\cite{FS}, and
Conlon, Fox, and Sudakov~\cite{CFS}. See also the papers of
\L uczak and R\"odl~\cite{LR} and Hunter and Sudakov~\cite{HS}
for special classes of graphs. Finally, the conjecture was proved
in 2025 by Arag\~ao, Campos, Dahia, Filipe, and
Marciano~\cite{ACDFM}, whose argument gives
$\IR(H)\leq 2^{900k}$.\footnote{To obtain this constant in the
notation of~\cite{ACDFM}, take $r=2$, $\delta=2^{-50}$, and
$N=2^{900k}$. Retaining $t\le 2k$ in (14) of Claim~2.9 gives
$|W|\ge 2^{900k-54(2k-t)}\ge 2^{300(k+t)}$. Thus Lemma~2.8
applies. Since $|W|\ge2^{792k}$, its bound $2^{-\delta^2|W|^2}$
suffices for the union bound over at most $2^N k^2 2^{2\binom{k}{2}}$
choices in (17).}
Their 59-page paper uses hypergraph containers and applies to any
fixed number $r$ of colors. For recent off-diagonal results see
Zhong, Kashima, and Mao~\cite{ZKM}, Andrades, Campos, Filipe, and
Kats~\cite{ACFK}, and Nenadov~\cite{Nenadov}.
Yang~\cite{Yang} used hypergraph containers to obtain
$\IR(F,H)\leq (2t/k)^{10^8 k}$ for $2\leq k=|V(F)|\leq t=|V(H)|$.
For the related problem of minimizing the number of edges in the
host graph, Wang and Yu~\cite{WY} determined the multicolor induced
size-Ramsey numbers of paths and even cycles up to constant factors.

Our first result gives an explicit upper bound on induced Ramsey
numbers for two colors.

\begin{theorem}\label{thm:IR}
If $H_1$ and $H_2$ are nonempty graphs and $s=|V(H_1)|+|V(H_2)|$, then
\[
 \IR(H_1,H_2)\le 19^s.
\]
In particular, $\IR(H)\le 361^k<2^{8.496k}$ for every graph $H$ on $k\ge1$ vertices.
\end{theorem}

The remainder of the paper is devoted to the following question.
How different are the three numbers $\RR(H)$, $\IW(H)$, and $\IR(H)$?

For any graph $H$ we have $\RR(H)\leq\IW(H)\leq\IR(H)$.
Gorgol and \L uczak~\cite{GL} introduced and studied the weak
induced Ramsey number and showed that for some graphs the weak
and strong induced Ramsey numbers are equal. However, already
for the path $P_4$ on four vertices the three Ramsey numbers are
distinct. Indeed, $\RR(P_4)=5$ and $\IR(P_4)=8$~\cite{HNR,SS},
whereas $\IW(P_4)=7$. For the last equality,
$\overline{C_7}\weakto(P_4,P_4)$ follows from the proof of
Chacko and Francis~\cite[Theorem~16]{ChF}. A finite check gives
$G\not\weakto(P_4,P_4)$ for every graph $G$ on six vertices.\footnote{Among
the $2^{15}$ edge sets on six labeled vertices, retain those for
which no four vertices induce degree sequence $(1,1,2,2)$. This
leaves $5{,}504$ sets. Forming the unions of all disjoint pairs
of retained sets gives all $32{,}768$ edge sets. Thus every graph
on six vertices admits a coloring with both color graphs
induced-$P_4$-free.}
Kostochka and Sheikh~\cite[Theorem~11]{KS} constructed a sequence
of graphs $H_n$ such that $\IR(H_n,P_3)/\IW(H_n,P_3)\geq5/4$.

Fox and Sudakov compared the classical and weak induced Ramsey
numbers in 2008. Their result~\cite[Theorem~6.1]{FS} implies that
$\max\IW(H)/\RR(H)$ tends to infinity with $k$, where the maximum
is taken over all $k$-vertex graphs $H$. This already holds for
broom trees, obtained by identifying the center of a star with an
endpoint of a path. As far as the corresponding maximum of
$\IR(H)/\IW(H)$ is concerned, to our knowledge it was not even
known whether it exceeds $1$ for infinitely many $k$.
We show that both ratios can grow without bound as $k$ grows.

\begin{theorem}\label{thm:compare}
There is a positive constant $c$ such that for every integer $k\ge2$,
\[
 \max_{|V(H)|=k}\frac{\IR(H)}{\IW(H)}\ge c(\log k)^{0.27}
 \qquad\text{and}\qquad
 \max_{|V(H)|=k}\frac{\IW(H)}{\RR(H)}\ge c\,\frac{k}{(\log k)^2}.
\]
Both bounds hold even when the maxima are taken only over connected
bipartite graphs.
\end{theorem}

All logarithms are natural unless a base is specified. We write
$[n]=\{1,\ldots,n\}$, call a $d$-element set a \emph{$d$-set}, and
denote the family of all $d$-sets from $X$ by $\binom{X}{d}$.
A subgraph isomorphic to a graph $H$ is called a \emph{copy} of $H$.
A monochromatic copy of $H$ in an edge-colored graph $G$ is a
\emph{strong copy} if it is induced in $G$ and a \emph{weak copy}
if it is induced in its color class. The \emph{red neighborhood}
of $v$, or its \emph{neighborhood in red}, is the set of vertices
$u$ such that $uv$ is a red edge. The blue neighborhood is defined
analogously. We omit floors and ceilings when clear from the context.
A family $\F$ of sets {\it shatters} a set $X$ if $\{X\cap F: F \in \F\}=2^X$.
We shall be repeatedly using the following
\begin{lemma}[Sauer--Shelah {\cite{Sauer,Shelah}}]
Let $X$ be an $n$-element set and let $\F\subseteq 2^X$.
Then $\F$ shatters at least $|\F|$ subsets of $X$.
In particular, if $\F$ shatters no set of size $d$, where
$1\leq d\leq n+1$, then
\[
  |\F|\leq \sum_{i=0}^{d-1}\binom{n}{i}.
\]
\end{lemma}

Section~\ref{sec:short-proof} gives a short proof of an exponential
bound for $\IR(H)$. Section~\ref{sec:IR} gives an independent proof
of the sharper bound in Theorem~\ref{thm:IR}.
Lemma~\ref{lem:host} provides a bipartite host graph.
Sections~\ref{sec:strong-weak} and~\ref{sec:classical-weak} prove
the first and second inequalities in Theorem~\ref{thm:compare},
respectively.

\begingroup
\setlength{\abovedisplayskip}{7pt plus 2pt minus 3pt}
\setlength{\belowdisplayskip}{7pt plus 2pt minus 3pt}
\setlength{\belowdisplayshortskip}{5pt plus 2pt minus 2pt}
\section{A short proof that \texorpdfstring{$\IR(H)<2^{25k}$}{IR(H) < 2\string^(25k)}}\label{sec:short-proof}
All monochromatic copies in this section are induced in the host graph.
We count graphs that admit a coloring avoiding $H$. The key is that
such a coloring severely restricts the possible neighborhoods on
some set of vertices.\\

\noindent\textbf{Claim.} \emph{For every graph $H$ on $k\ge1$ vertices,
$\IR(H)<2^{25k}$.}
\begin{proof}
Assume $k\ge2$, as the case $k=1$ is immediate. Let $V(H)=[k]$ and $H_i=H[\{1,\ldots,i\}]$. Let
$N=k\cdot2^{12(2k-2)}<2^{25k}$ and $q=\binom N2$.
Call a graph on $[N]$ \emph{bad} if it has a red--blue edge
coloring with no monochromatic $H$. We shall show that fewer than $2^{\binom{N}{2}}$
graphs are bad.\\

For each bad graph $G$, fix a red--blue coloring with no monochromatic $H$.
Choose one triple $(U,i,j)$ minimizing $i+j$ among all triples
with $U\subseteq V(G)$, $1\le i,j\le k$ such that
$|U|=k\cdot2^{12(i+j-2)}$ and $G[U]$ contains neither a red $H_i$
nor a blue $H_j$. Such a triple exists since $(V(G),k,k)$
satisfies both conditions. A single vertex is a copy of $H_1$ in both colors, so
$i,j\ge2$. For each bad graph $G$, call a triple $(U,i,j)$ {\it a bad triple for $G$} if it can be chosen as above for some red--blue coloring of $G$ with no monochromatic $H$.
\\

For any $1<i,j\leq k$, let $d=d(i,j)=k\cdot2^{12(i+j-3)}\ge 2^{12}k$ and  $a=a(i,j)=2^8d(i,j)$, so $|U| = 2^4 a$. 
Let {\it Property $\star(i,j)$} of a colored graph mean  that every $d$-set of vertices induces a graph that contains  both a
red $H_{i-1}$ and a blue $H_{j-1}$.  If $(U,i,j)$ is a bad triple, then the corresponding colored graph induced by $U$  has property $\star(i,j)$. Indeed, if  some $D\subseteq U$ with $|D|=d$  does not induce  a red
$H_{i-1}$, we could take $(D,i-1,j)$ instead of $(U,i,j)$, contradicting the minimality of $i+j$. Similarly, if $D$ does not induce  a blue
$H_{j-1}$, we could take $(D,i,j-1)$.\\

Next, we fix a triple $(U,i,j)$. Let $\G(U,i,j)$ be the set of all bad graphs $G$ on $[N]$ for which $(U,i,j)$ is a bad triple.
Let $A$ consist of the first $a=a(i,j)$ vertices of $U$.  Recall that $|U|=2^4a$ and $|U\setminus A|=15a$. 
 We fix a graph $F$ on $A$ and a red--blue coloring $\sigma$ of $F$ that has property $\star(i,j)$ on $A$.
We shall count in how many ways one can extend $F$ to a bad graph from $\G(U,i,j)$ and then sum over all possible choices of $(U,i,j)$, $F$ and $\sigma$.
For that we shall consider each vertex $v\in U\setminus A$ and bound the number $\nu_v$ of its possible neighborhoods in $A$. Put $\nu=\nu(U,i,j)=\max_{F,\sigma,v}\nu_v$, or $0$ if there are no such choices. Then
\[
 |\G(U,i,j)|\leq \#\{(F,\sigma)\}\cdot\nu^{15a}\cdot 2^{\binom{N}{2}-\binom a2-15a^2},
\]
where the second term counts the number of way to choose the edges from $15a$ vertices of  $U\setminus A$ to $A$ and  the last terms counts the number of ways to choose all the remaining pairs of vertices not incident to $A$.
Note that $\#\{(F,\sigma)\}\leq 3^{\binom a2}$ since each pair of vertices in $A$ can be a red edge, a blue edge or a non-edge. Summing over all sets $U$ of size $16a$ and all pairs $(i,j)$, we obtain the following bound on the total number $x$ of bad graphs.
\begin{align}\label{eq}
 x &\le \sum_{i,j=2}^k\ \sum_{\substack{U\subseteq[N]\\ |U|=16a}}|\G(U,i,j)|
 \leq k^2\max_{U,i,j}\bigl\{N^{16a}|\G(U,i,j)|\bigr\}\nonumber \\
 &\leq k^2\max_{U,i,j}
    \left\{N^{16a}\,3^{\binom a2}\,\nu(U,i,j)^{15a}\,2^{q-\binom a2-15a^2}\right\}.
\end{align}

It remains to bound $\nu_v$.
Fix a coloring $\sigma$ of a graph $F$ on $A$ that satisfies property $\star(i,j)$.
Let $R,B,Z$ partition $A$ so that if $v$ sends red edges to $R$, blue edges to $B$ and no edges to $Z$, then the resulting extension of $\sigma$ to $A\cup \{v\}$ has no red copy of $H_i$ and no blue copy of $H_j$.
Fix $B$. The possible sets $R$ cannot \emph{shatter} a $d$-set
$D\subseteq A\setminus B$, that is, realize every subset of $D$
as $R\cap D$. Indeed, take a red $H_{i-1}$ in $D$. Shattering
would let us choose $R\cap D$ to be precisely the images of the
neighbors of $i$ in $H_i$. Since $B\cap D=\varnothing$, $v$ would
then complete an induced red $H_i$.
Thus by the Sauer--Shelah lemma~\cite{Sauer,Shelah}, each $B$ allows at most $M$ possible sets $R$, where
$ M=\sum_{\ell<d}\binom a\ell
 \le 2^{8d}(1+2^{-8})^a\le (2^8e)^d<2^{10d}.$ The same bound holds by first fixing $R$ and then estimating the number of allowed sets $B$. Here and below we use
$\sum_{\ell\le t}\binom a\ell\le z^{-t}(1+z)^a$ for $0<z<1$,
since $z^\ell\ge z^t$ for $\ell\le t$.
Since $R,B,Z$ partition $A$, at least one has size at most $a/3$.
If it is $Z$, then choosing $Z$ determines $R\cup B$. If it is $R$ or $B$, then choosing that set and
its color leaves at most $M$ choices for the other color.
Thus the number of possible uncolored neighborhoods $R\cup B$ of $v$ in $A$ satisfies
\[
 \nu_v \le (1+2M)\sum_{\ell\le a/3}\binom a\ell
 \le 2^{11d}\,2^{a/3}(3/2)^a
 < 2^{11d}\,2^{a-20d}=2^{a-9d}.
\]
Indeed, $1+2M\le2^{11d}$ since $d\ge2$. Also $3^{17}<2^{27}$ gives
$\log_2(3/2)+1/3<47/51<59/64$, and $59a/64=a-20d$. Plugging the bound on $\nu$ into~\eqref{eq} gives us the bound on $x$, the number of bad graphs
\begin{align*}
 x
 &\le k^2\max_{i,j} \left\{N^{16a}\,3^{\binom a2}\,(2^{a-9d})^{15a}\,2^{\binom{N}{2}-\binom a2-15a^2}\right\}\\
 &\le k^2\max_{i,j}2^{\binom{N}{2}+16a\log_2N+\binom a2-135ad} \le k^2\max_{i,j}2^{\binom{N}{2}+ad+128ad-135ad}\\
&= k^2\max_{i,j}2^{\binom{N}{2}-6ad} \le k^2\,2^{\binom{N}{2}-6k}<2^{\binom{N}{2}}.
\end{align*}
In the third inequality we used $16\log_2 N<400k<d,\ \tbinom a2\le a^2/2=128ad$.
Hence some graph $G$ on $[N]$ satisfies $G\indto(H,H)$.
\end{proof}

\section{The better upper bound on $\IR(H)$}\label{sec:IR}
Let $s=|V(H_1)|+|V(H_2)|$. All monochromatic copies in this section
are induced in the host graph. A coloring \emph{avoids} $(H_1,H_2)$
if it contains neither a red $H_1$ nor a blue $H_2$.

As in Section~\ref{sec:short-proof}, we count graphs that have a coloring that avoids $(H_1,H_2)$. This time we mark each nonedge with $0$ or $1$.
Thus each pair of vertices has three possibilities, an edge or a
nonedge with either mark. The marks have no effect on copies of
$H_1$ or $H_2$. They allow us to count the choices of a neighborhood
and of colors on the new edges together.

\subsection{Counting extensions of a fixed coloring by one vertex}

For $i=1,2$, assume $|V(H_i)|\ge2$, fix $h_i\in V(H_i)$ and put
$H_i^-=H_i-h_i$. Fix a marked graph $F$ on a set $A$ of $a$ vertices, an $(H_1,H_2)$-avoiding
coloring $\sigma$ of $F$ and a new vertex $v$. In how many ways
can we extend $(F,\sigma)$ to $A\cup\{v\}$ so that the coloring
still avoids $(H_1,H_2)$? Denote this number by $K(F,\sigma)$.
For each $u\in A$ we specify whether $uv$ is a red edge, a blue
edge, a nonedge marked $0$ or a nonedge marked $1$.

Let $S$ be the neighborhood of $v$ and let $C$ consist of its red
neighbors together with the vertices $u$ for which $uv$ is a
nonedge marked $1$. Conversely, given $C,S\subseteq A$, the edges
to $C\cap S$ are red and those to $S\setminus C$ are blue. Of the
new nonedges, precisely those to $C\setminus S$ are marked $1$.
Thus every extension is specified by a unique pair $(C,S)$.
For fixed $C$, let $\mathcal N_C$ be the family of all $S$ for
which the resulting coloring avoids $(H_1,H_2)$.

\begin{lemma}\label{lem:extend}
Let $m,d\ge0$. Suppose that in the fixed coloring $\sigma$ every
subset of $A$ of size greater than $m$ contains both a red $H_1^-$
and a blue $H_2^-$, and every subset of size greater than $d$
contains at least one of the two. Then
\begin{equation}\label{eq:extension-count}
 K(F,\sigma)=\sum_{C\subseteq A}|\mathcal N_C|
 \le 3^a\,2^{-a/4+2m+5d}.
\end{equation}
\end{lemma}

\begin{proof}
We shall use the Sauer--Shelah
lemma~\cite{Sauer,Shelah} twice. Recall that it claims that  every family of sets shatters
at least as many sets as it has members. Fix $C$. By the Sauer--Shelah lemma, $|\mathcal N_C|$ is at most the number
of sets $U$ shattered by $\mathcal N_C$. Summing over $C$ gives
\[
 K(F,\sigma)\le \bigl|\{(C,U): C,U\subseteq A,\ \mathcal N_C
                 \text{ shatters }U\}\bigr|.
\]
Fix such a pair $(C,U)$ and put $P=C\cap U$. We claim that $P$
contains no red $H_1^-$. Indeed, given such a copy, we could choose
$S\in\mathcal N_C$ with $S\cap U$ precisely the images of the
neighbors of $h_1$ in $H_1$, since $\mathcal N_C$ shatters $U$.
All the edges from $v$ to these vertices would be red, and $v$
would be nonadjacent to the other vertices of the copy. This would
give an induced red $H_1$. Similarly, $U\setminus P$ contains no
blue $H_2^-$. Thus $|P|,|U\setminus P|\le m$ and $|U|\le 2m$.

Next, fix $U$ and count the sets $C$ for which $\mathcal N_C$
shatters $U$. Let $\mathcal R_U$ be the family of sets $P=C\cap U$
arising from such $C$. If $\mathcal R_U$ shatters $D\subseteq U$,
then some $P$ contains $D$ and some $P'$ is disjoint from $D$.
Since $D\subseteq P$, it contains no red $H_1^-$. Since
$D\subseteq U\setminus P'$, it contains no blue $H_2^-$.
Although $P$ and $P'$ may come from different choices of $C$,
both statements concern the same coloring $\sigma$ of $F$.
It follows that $|D|\le d$.

By the Sauer--Shelah lemma, $|\mathcal R_U|$ is at most the number of subsets
$D\subseteq U$ of size at most $d$. For each $P\in\mathcal R_U$
there are at most $2^{a-|U|}$ choices for $C$ outside $U$. Hence
\begin{equation}\label{eq:shattering}
 K(F,\sigma)\le \sum_{\substack{U\subseteq A\\ |U|\le 2m}}
       2^{a-|U|}|\mathcal R_U|
 \le \sum_{\substack{D\subseteq U\subseteq A\\ |U|\le 2m,\ |D|\le d}}
       2^{a-|U|}.
\end{equation}

In the last sum of~\eqref{eq:shattering}, multiply each term by
$2^{2m-|U|}2^{5(d-|D|)}\ge1$ and drop the size restrictions. Then
\[
 K(F,\sigma)\le 2^{2m+5d}\sum_{D\subseteq U\subseteq A}2^{a-2|U|-5|D|}
 =2^{2m+5d}\left(2+\frac12+\frac1{64}\right)^a.
\]
Indeed, each vertex contributes $2$ outside $U$, $1/2$ in
$U\setminus D$ and $1/64$ in $D$. Since
$2+1/2+1/64=161/64<3\cdot 2^{-1/4}$, this gives~\eqref{eq:extension-count}.
\end{proof}

\subsection{Proof of Theorem~\ref{thm:IR}}

Call a marked graph on $[n]$ \emph{bad} if it admits a coloring
avoiding $(H_1,H_2)$. Let $B(H_1,H_2;n)$ be the number of such
graphs. Put $q=\binom n2$. We shall prove by induction on
$s=|V(H_1)|+|V(H_2)|$ that for every pair of nonempty graphs
$H_1,H_2$ with this sum and every $n\ge1$,
\begin{equation}\label{eq:ind}
 B(H_1,H_2;n)<3^q\,2^{1000n-1000n^2/19^s}.
\end{equation}

For $n=19^s$ the right-hand side is $3^q$, the total number of
marked graphs on $[n]$. Thus some marked graph is not bad.
Forgetting its marks gives a graph $G$ with $G\indto(H_1,H_2)$,
as desired. We may assume $n\ge19^s$, since otherwise the
right-hand side of~\eqref{eq:ind} exceeds $3^q$.

If either $H_1$ or $H_2$ has one vertex, there are no bad graphs.
If each of $H_1$
and $H_2$ has two vertices, a bad graph must be either empty or complete.  There are at most $2^q$ bad marked
graphs in either case. For $s=4$, we have $2^q < 3^q\,2^{1000n-1000n^2/19^s}$. This gives~\eqref{eq:ind}. 
We may therefore assume that both targets $H_1$ and $H_2$  have at least two vertices and $s\ge5$.
Assume also  that~\eqref{eq:ind} holds for all graph pairs with smaller order sum and
every number of vertices in the host graph. As before, fix
$h_j\in V(H_j)$ and put $H_j^-=H_j-h_j$ for $j=1,2$.\\

For each bad marked graph $G$, fix one $(H_1, H_2)$-avoiding coloring $\sigma_G$. This coloring $\sigma_G$ will stay fixed for the rest of the proof.
We shall choose pairwise disjoint sets $X_1,\ldots,X_t$,  one at a time, each
missing a red $H_1^-$ or a blue $H_2^-$ in this coloring.
If $X_i$ contains no red $H_1^-$, we can replace $H_1$ by $H_1^-$
when applying induction to $G[X_i]$. Similarly, if $X_i$ contains
no blue $H_2^-$, we can replace $H_2$ by $H_2^-$. Thus the sum of
the orders of the targets drops to $s-1$ if just one copy is
missing and to $s-2$ if both are missing. In the latter case the
quadratic term in the exponent in~\eqref{eq:ind} gains an extra
factor of $19$. This motivates the following choice of weights.\\

Give each set $X\subseteq[n]$ weight $w(X)=0$ if it contains both
a red $H_1^-$ and a blue $H_2^-$ in $\sigma_G$. If it contains
neither, let $w(X)=19|X|$. Otherwise let $w(X)=|X|$.\\

Put $h=n/1000$. As long as some set of remaining vertices has
weight at least $h$, choose a set $X_i$ of maximum weight and
remove it, breaking ties arbitrarily. Let $Y$ be the possibly empty
set left at the end. Denote by $\mathcal P$ the ordered partition
$(X_1,\ldots,X_t,Y)$ together with the information, for each $X_i$,
whether it is missing just a red $H_1^-$, just a blue $H_2^-$,
or both. Each $X_i$ has at least $h/19$ vertices, so $t\le19000$.
To specify $\mathcal P$, it suffices to assign to each vertex
either the label $Y$ or the index $i$ and one of the three
possibilities for $X_i$. Since $1+3\cdot19000<2^{16}$, there are
fewer than $2^{16n}$ choices for $\mathcal P$.\\

Fix $\mathcal P$ and let $\G(\mathcal P)$ be the family of bad
marked graphs for which we chose $\mathcal P$. 
We shall show that
\begin{equation}\label{eq:partition-bound}
 |\G(\mathcal P)|\le 3^q\,2^{1000n-1026n^2/19^s}.
\end{equation}

Let, for our fixed $\mathcal P$, 
$ b_i=|X_i|,$ $w_i=w(X_i),$  $L=\sum_{i=1}^t b_iw_i.$
The larger $L$ is, the more we gain from induction on the $X_i$.
The smaller $L$ is, the fewer choices we have when putting the
vertices back.\\

Fix $i$ and put $q_i=\binom{b_i}{2}$. For every $G\in\G(\mathcal P)$,
the restriction of $\sigma_G$ to $X_i$ still avoids $(H_1,H_2)$.
If just a red $H_1^-$ is missing, it therefore avoids $(H_1^-,H_2)$,
and if just a blue $H_2^-$ is missing, it avoids $(H_1,H_2^-)$.
In either case we apply~\eqref{eq:ind} with $n$ replaced by $b_i$
and $s$ by $s-1$. If both are missing, the coloring avoids
$(H_1^-,H_2^-)$ and we apply~\eqref{eq:ind} with $b_i$ and $s-2$.
The induction hypothesis applies even when $b_i$ is small, since
we proved the bound for every host size at each smaller sum.
In the first two cases $w_i=b_i$ and in the last $w_i=19b_i$.
Thus $b_i^2/19^{s-1}$ in the first two cases and $b_i^2/19^{s-2}$
in the last are both equal to $19b_iw_i/19^s$. Hence in all cases
there are at most
\[
 3^{q_i}\,2^{1000b_i-1000\cdot19 b_iw_i/19^s}
\]
choices for the marked graph $G[X_i]$. We only used the coloring
to show that $G[X_i]$ is bad for the smaller pair.
The $X_i$ are disjoint, and each of the $q-\sum_i q_i$
remaining pairs has three choices. Hence, using inequality  $\sum_i b_i\le n$,
\begin{align*}
 |\G(\mathcal P)|
 &\le 3^{q-\sum_i q_i}\prod_{i=1}^t
      3^{q_i}\,2^{1000b_i-1000\cdot19 b_iw_i/19^s}\\
 &=3^q\,2^{1000\sum_i b_i-1000\cdot19L/19^s}
 \le 3^q\,2^{1000n-19000L/19^s}.
\end{align*}

Suppose, for a contradiction, that~\eqref{eq:partition-bound} fails.
Then the preceding bound gives $19000L<1026n^2$, that is,
$L<54nh$.
We now count the pairs $(G,\sigma_G)$ with $G\in\G(\mathcal P)$
by adding the vertices one at a time, first those of $Y$, then
those of $X_t,X_{t-1},\ldots,X_1$, in increasing order of labels
within each part.
At each step we consider only those marked graphs with their
colorings that arise as restrictions of some $(G,\sigma_G)$,
where $G\in\G(\mathcal P)$. We bound the number of ways to
extend each such pair by the next vertex.
Suppose that we have already added $a$ vertices and are about to
add a vertex of $X_i$. All $a$ vertices were still present when
we chose $X_i$, so every subset of them has weight at most $w_i$.
Thus a subset missing at least one of the two smaller copies has
size at most $w_i$, and one missing both has size at most $w_i/19$.
By Lemma~\ref{lem:extend} with $m=w_i$ and $d=w_i/19$, there are
at most
\[
 3^a\,2^{-a/4+43w_i/19}
\]
possible extensions of the marked graph and its coloring.
For a vertex of $Y$, the stopping rule gives the same bound
with $h$ in place of $w_i$. Since we fixed one coloring per graph, multiplying these bounds
over all vertices gives
\begin{align*}
 |\G(\mathcal P)| &\le 3^q\,2^{-q/4+(43/19)(h|Y|+L)}\le 3^q\,2^{-q/4+(43/19)\cdot55nh} \\
 &=3^q\,2^{n/8-n^2/1900}\le 3^q\,2^{1000n-1026n^2/19^s},
\end{align*}
where the last inequality follows from $s\ge5$ and
$1026/19^5<1/1900$. This contradiction proves~\eqref{eq:partition-bound}.
Each bad
marked graph belongs to exactly one of the families $\G(\mathcal P)$.
Summing over the fewer than $2^{16n}$ choices of $\mathcal P$ gives
\[
 B(H_1,H_2;n)=\sum_{\mathcal P}|\G(\mathcal P)|
 \le 2^{16n}\,3^q\,2^{1000n-1026n^2/19^s}
 <3^q\,2^{1000n-1000n^2/19^s},
\]
since $26n^2/19^s\ge26n>16n$. This proves~\eqref{eq:ind}.\hfill$\square$

\endgroup

\section{Comparing strong and weak induced Ramsey numbers}\label{sec:strong-weak}
For a strong copy the host must already induce the desired graph
on the chosen vertices. For a weak red copy we need only prescribe
which edges are red. We exploit this distinction by prescribing
many different neighborhoods on a small set of centers.

\subsection{Construction of $J(s,b)$ and $H_k$}\label{sec:J-parameters}
For positive integers $s,b$, let $J(s,b)$ be the bipartite graph
with parts $[4s]$ and $\binom{[4s]}{3s}\times[b]$, where $i$ is
adjacent to $(S,j)$ if and only if $i\in S$. We call the vertices
of $[4s]$ the \emph{centers}. Thus each $3s$-set of centers is the
neighborhood of exactly $b$ vertices in the other part.

\begin{figure}[H]
\RamseyFigureSetup
\centering
\scalebox{0.85}{%
\begin{tikzpicture}[Ramsey graph]
  \foreach \i in {1,...,8}{
    \coordinate (c\i) at ({17*(\i-4.5)},43);
    \ifnum\i=3 \def\ink{graphink}\else
      \ifnum\i=6 \def\ink{graphink}\else \def\ink{graphfocus}\fi\fi
    \node[above=3.1mm,text=\ink] at (c\i) {$\i$};
  }
  \foreach \g/\x/\tint/\members in {
    1/-49/graphtint/{1,2,3,4,5,6},
    3/49/graphtint/{3,4,5,6,7,8},
    2/0/graphwash/{1,2,4,5,7,8}}{
    \coordinate (p\g) at (\x,0);
    \coordinate (l\g) at ([xshift=-7.6mm]p\g);
    \coordinate (r\g) at ([xshift=7.6mm]p\g);
    \fill[\tint,rounded corners=3.8mm]
      ([shift={(-11.6mm,-3.8mm)}]p\g) rectangle
      ([shift={(11.6mm,3.8mm)}]p\g);
    \ifnum\g=2 \tikzset{grouplabel/.style={below=5.1mm,text=graphfocus}}
    \else      \tikzset{grouplabel/.style={below=5.1mm}}\fi
    \node[grouplabel] at (p\g) {$S=\{\members\}$};
    \ifnum\g=2 \tikzset{edges/.style={draw=graphfocus,line width=.86pt,
       preaction={draw=white,line width=2.0pt}}}
    \else \tikzset{edges/.style={draw=graphedge!68,line width=.53pt}}\fi
    \draw[edges] foreach \i in \members
      { (c\i) to[bend right=1.2] (l\g) (c\i) -- (p\g)
        (c\i) to[bend left=1.2] (r\g) };
  }
  \foreach \x in {-24.5,24.5} \node at (\x,0) {$\cdots$};
  \foreach \v in {c3,c6,l1,p1,r1,l3,p3,r3} \node[vertex] at (\v) {};
  \foreach \v in {c1,c2,c4,c5,c7,c8,l2,p2,r2} \node[selected vertex] at (\v) {};
\end{tikzpicture}%
}
\caption{Three of the $\binom{8}{6}=28$ triples in $J(2,3)$. The vertices
  $(S,1),(S,2),(S,3)$ have the same neighborhood $S$. The highlighted triple
  is adjacent to all centers except $3$ and $6$.}\label{fig:J}\end{figure}
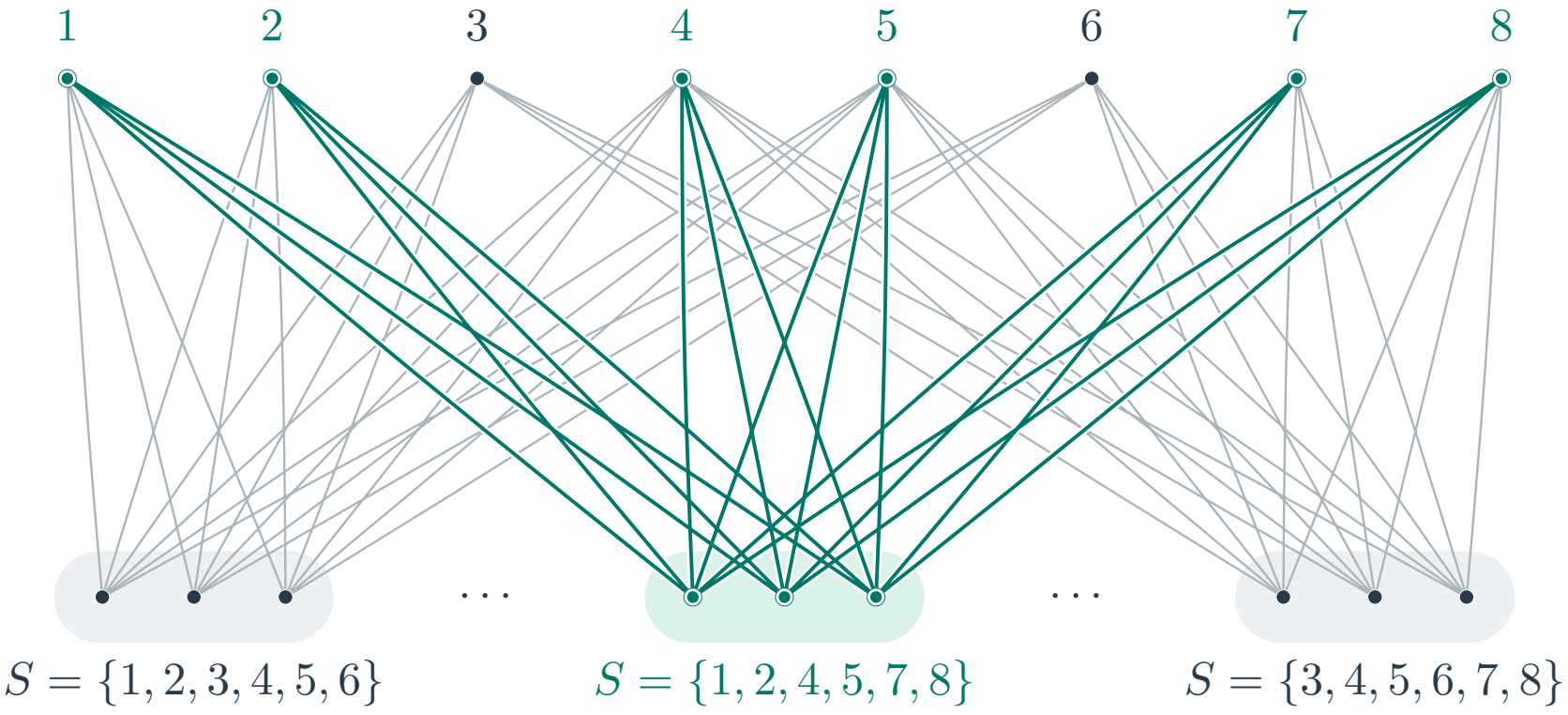

For sufficiently large $k$, put
\[
 s=\left\lfloor\frac{\log\log k}{4}\right\rfloor,\qquad
 m=\binom{4s}{3s},\qquad b=\left\lfloor\frac{k-4s}{m}\right\rfloor.
\]
To obtain $H_k$, start with $J(s,b)$ and choose $k-4s-mb$ distinct
$3s$-sets $S$ of centers. For each chosen $S$, add one vertex with
neighborhood $S$. Thus $H_k$ has $k$ vertices and is an induced
subgraph of $J(s,b+1)$. It is connected since any two centers have
a common neighbor and every other vertex has a center as a neighbor.
Since $m\le 2^{4s}$ and $s=O(\log\log k)$, we have
$mb\sim k$ and $\log b\sim\log k$.

\subsection{A lower bound on $\IR(H)$}
\begin{lemma}\label{prop:strong}
Every graph $H$ with $k\ge1$ vertices and $e(H)$ edges satisfies
\[
 \IR(H)\ge \frac{k}{e}\,2^{(e(H)-1)/k}.
\]
In particular, $\IR(H_k)=\Omega(k\,8^s)$.
\end{lemma}

\begin{proof}
Take a graph $G$ of order $n=\IR(H)$ with $G\indto(H,H)$ and
color its edges independently red or blue with equal probability,
as in Erd\H{o}s's argument~\cite{Erdos47}.
Each $k$-set induces just one graph, so its probability of giving
a strong monochromatic copy is at most $2^{1-e(H)}$. Hence
\[
 1\le\binom nk 2^{1-e(H)}\le (en/k)^k2^{1-e(H)}.
\]
Rearranging gives the bound. For $H_k$ we have
$e(H_k)=3s(k-4s)$, so $(e(H_k)-1)/k=3s-o(1)$.
\end{proof}

\subsection{An upper bound on $\IW(J(s,b))$}

For a color $c$ write $N_c(v)$ for the neighbors of $v$ in $G_c$,
and put $d_c(v;W)=|N_c(v)\cap W|/|W|$ for $W\ne\varnothing$.
The following lemma provides a bipartite host graph with degree
bounds for every sufficiently large subset $U'$ of $U$. We shall show that this graph $G$ satisfies $G\weakto (J(s,b), J(s,b))$, for appropriately chosen parameter $N$.

\begin{lemma}\label{lem:host}
Let $N\ge b\ge1$ be integers, $0<p<1$ and $\varepsilon>0$.
If $\varepsilon^2\sqrt b\ge2$, there is a bipartite graph $G$ with
parts $U,V$ of sizes $b,N$ such that, for every $U'\subseteq U$ with
$|U'|\ge\sqrt b$, at least $N/2$ vertices $v\in V$ satisfy
\[
 (p-\varepsilon)|U'|\le |N_G(v)\cap U'|\le (p+\varepsilon)|U'|.
\]
\end{lemma}

\begin{proof}
Choose each edge between $U$ and $V$ independently with probability
$p$. For fixed $U'\subseteq U$ of size at least $\sqrt b$,
Hoeffding's inequality bounds the probability that a given $v\in V$
violates the degree condition by
$2\exp(-2\varepsilon^2|U'|)\le2e^{-4}<1/16$.
The events are independent over $v$. Taking a union bound over $U'$
and over sets of $\lceil N/2\rceil$ violating vertices gives a
failure probability less than
\[
 2^b\binom{N}{\lceil N/2\rceil}(1/16)^{N/2}
 \le 2^{b-N}\le1.\qedhere
\]
\end{proof}

\begin{lemma}\label{lem:weak-J}
Suppose $b\to\infty$ and $s\,24^s=o(\log b)$. Then, for all
sufficiently large $b$,
\[
 \IW(J(s,b))\le b+8b\,24^s.
\]
\end{lemma}

\begin{proof}
Put $N=8b\,24^s$ and take the bipartite graph $G$ of
Lemma~\ref{lem:host} with parts $U,V$ of sizes $b,N$,
$p=7/8$ and $\varepsilon=1/24$. Fix a red--blue coloring of $G$.
We shall choose a color and $4s$ distinct centers in $U$. For each
$3s$-set of centers we need at least $b$ vertices of $V$ adjacent
in that color to precisely those centers. The difficulty is to
choose the same centers for all these neighborhoods. We shall use a set $X\subseteq U$ of size at least $\sqrt b$ such
that, for either color $c$, any $A\subseteq X$ with $|A|\ge {|X|}/{2^{4s+1}}$,
\[
 \sum_{v\in V}\bigl(d_c(v;A)-d_c(v;X)\bigr)^2=o(b).
 \tag{$\ast$}
\]
We shall show that such an $X$ exists  at the end of the proof.\\


By Lemma~\ref{lem:host}, at least $N/2$ vertices of $V$ have
relative degree into $X$ between $5/6$ and $11/12$. For at least
$N/4$ of them, the same color, say red, occurs on at least half
of their edges to $X$. Let $Y$ be the set of these vertices and
write $d_v=d_{\red}(v;X)$. Then, $|Y|\ge N/4 =  2b\,24^s$,  for each  $v\in Y$
$ \frac5{12}\le d_v\le\frac{11}{12}$.\\

Let $H$ be a bipartite graph with parts $X$ and $Y$ and all edges between $X$ and $Y$ that are red in the original coloring. It is sufficient to find an induced copy of $J(s,b)$ in $H$.
For the remainder of the proof, we shall only discuss the graph $H$.  So, for every $v\in Y$, $d_v = d(v; X)$ is the degree of $v$ in $H$ divided by $|X|$.
Let $d(v; A)= |N_H(v)\cap A|/|A|$.  Recall that $|Y| \geq 2b\cdot 24^s$ and $|X| \geq \sqrt{b}$.\\

We choose $4s$ distinct centers $u_1,\ldots,u_{4s}$ from $X$ greedily, one at a time.
Fix a $3s$-set $S\subseteq[4s]$. We say that a  vertex $v\in Y$ {\it matches}  $S$
if it has an edge to the $i$th center exactly when $i\in S$.
On $[5/12,11/12]$ the function $x^3(1-x)$ has its minimum at
$5/12$, where it equals $875/20736>1/24$. By continuity we can
fix $0<\eta<1/12$ so small that throughout this interval
 $(x-\eta)^3(1-x-\eta)\ge 1/24.$
 Consider a step $i$ and assume that the centers $u_1, \ldots, u_i$ have been chosen. 
 Let $$Y_{i,S}= \{v\in Y:  vu_j\in E(H) \text{ if } j\in S\cap [i]; ~~ vu_j \not\in E(H) \text{ if } j\in [i]\setminus S\},$$
  i.e., the set $Y_{i,S}$ consists of all $v$'s that could potentially match $S$ after all the centers are being chosen.
 Let the total weight for $S$ at a step $i$ be 
 
 $$w_i(S)= \sum_{v\in Y_{i, S}} (d_v-\eta)^{e_i} (1-d_v-\eta)^{e^-_i},$$ 
 where $e_i:= |S\setminus  [i]|$ is the number of edges that still need to be realised incident to $v$ and the set of  centers still to be celected; 
$e^-_i:= s - |[i]\setminus S|$ is the number of  such non-edges. 
Initially, let $Y_{0, S}=Y$, so we have $e_0=3s$ and $e^-_0=s$, and  $w_0(S)\geq |Y|\cdot 24^{-s}\ge 2b$. At the end $e_{4s}=e^-_{4s}=0$, so the total weight $w_{4s}(S)$
is exactly the number of vertices matching $S$. We shall choose
each center so that the sequence $w_0(S), w_1(S), \ldots, w_{4s}(S)$ is non-decreasing.\\

Suppose that we have chosen distinct centers $u_1,\ldots,u_i$,
where $0\le i<4s$, so that
$ w_0(S)\le w_1(S)\le\cdots\le w_i(S)$
for every $3s$-set $S\subseteq[4s]$. We shall show that for each
such $S$, fewer than $|X|/2^{4s+1}$ choices of $u_{i+1}\in X$
give $w_{i+1}(S)<w_i(S)$. Fix $S$. For each $v\in Y_{i,S}$ put
$a_v=(d_v-\eta)^{e_{i+1}}(1-d_v-\eta)^{e^-_{i+1}}.$
Thus $a_v$ is the contribution of $v$ to $w_{i+1}(S)$ if
$v\in Y_{i+1,S}$. Otherwise its contribution is zero. To obtain
$a_v$ from the contribution of $v$ to $w_i(S)$, we omit one
factor, namely $d_v-\eta$ if $i+1\in S$ and $1-d_v-\eta$ if
$i+1\notin S$. In particular, $0\le a_v\le 1$ and
$
 \sum_{v\in Y_{i,S}}a_v\ge w_i(S)\ge w_0(S)\ge 2b.$

Let $A$ be the set of all choices of $u_{i+1}\in X$ for which
$w_{i+1}(S)<w_i(S)$. Suppose that $|A|\ge |X|/2^{4s+1}$.
If $i+1\in S$, each $v\in Y_{i,S}$ contributes $a_v$ for exactly
$|N_H(v)\cap A|$ choices in $A$. Summing the inequality over $A$
and dividing by $|A|$, we obtain
\[
 \sum_{v\in Y_{i,S}}a_v d(v;A)<w_i(S)
 =\sum_{v\in Y_{i,S}}a_v(d_v-\eta).
\]
If $i+1\notin S$, counting non-neighbors instead gives
\[
 \sum_{v\in Y_{i,S}}a_v(1-d(v;A))<w_i(S)
 =\sum_{v\in Y_{i,S}}a_v(1-d_v-\eta).
\]
In either case, rearranging and applying Cauchy--Schwarz gives
\[
 \eta\sum_{v\in Y_{i,S}}a_v
 <\left|\sum_{v\in Y_{i,S}}a_v\bigl(d(v;A)-d_v\bigr)\right|
 \le\left(\sum_{v\in Y_{i,S}}a_v^2\right)^{1/2}
    \left(\sum_{v\in Y_{i,S}}(d(v;A)-d_v)^2\right)^{1/2}.
\]
Squaring, using $a_v^2\le a_v$ and dividing by $\sum_{v\in Y_{i,S}}a_v$,
we obtain by~$(\ast)$
\[
 2b\eta^2\le\eta^2\sum_{v\in Y_{i,S}}a_v
 <\sum_{v\in Y_{i,S}}(d(v;A)-d_v)^2=o(b).
\]
This contradicts the fact that $\eta>0$ is fixed.
Thus $|A|<|X|/2^{4s+1}$.

Since there are $\binom{4s}{3s}\le 2^{4s}$ choices of $S$, at least
$|X|/2$ vertices of $X$ satisfy $w_{i+1}(S)\ge w_i(S)$ for every
$S$ simultaneously. As $|X|\ge\sqrt b$ and $4s=o(\sqrt b)$, we
can choose one of these vertices distinct from $u_1,\ldots,u_i$.
This completes the induction.

After $4s$ steps, for each $3s$-set $S\subseteq[4s]$ we have
$ |Y_{4s,S}|=w_{4s}(S)\ge w_0(S)\ge 2b.$
The sets $Y_{4s,S}$ are pairwise disjoint, since each vertex of
$Y$ has a unique neighborhood among the chosen centers. Taking
$b$ vertices from each $Y_{4s,S}$ together with $u_1,\ldots,u_{4s}$
gives an induced copy of $J(s,b)$ in $H$.\\

It remains to show that there is a set $X$ satisfying~$(\ast)$
with $|X|\ge\sqrt b$. For this we return to the original coloring
of $G$. For each nonempty $B\subseteq U$ put
\[
 Q(B)=\sum_{v\in V}\sum_{c\in\{\red,\text{blue}\}}d_c(v;B)^2,
 \qquad \lambda=\frac{2N}{\log b}.
\]
Choose $X$ maximizing $Q(B)+\lambda\log |B|$ over all such $B$.
For each $v\in V$ the two relative degrees into $B$ sum to at
most one, so $0\le Q(B)\le N$. Comparing $X$ with $U$ gives
$N+\lambda\log |X|\ge Q(X)+\lambda\log |X|
 \ge Q(U)+\lambda\log b\ge 2N.$
Thus $\log |X|\ge (\log b)/2$ and $|X|\ge\sqrt b$.

Fix a color $c$ and a set $A\subseteq X$ with
$|A|\ge |X|/2^{4s+1}$. If $A=X$, then $(\ast)$ holds trivially.
Otherwise put $B=X\setminus A$ and $t=|A|/|X|$. For each $v\in V$,
$ d_c(v;X)=t\,d_c(v;A)+(1-t)d_c(v;B).$
Thus $tQ(A)+(1-t)Q(B)-Q(X)$ is the sum, over all vertices of $V$
and both colors, of the weighted squared deviations from these
averages. Keeping only the terms for $A$ and the fixed color $c$
gives the first inequality below. The second follows from the
maximality of $X$ applied to $A$ and $B$ separately. Then 
$
 t\sum_{v\in V}\bigl(d_c(v;A)-d_c(v;X)\bigr)^2
 \le tQ(A)+(1-t)Q(B)-Q(X)
 \le \lambda\left(t\log\frac1t+(1-t)\log\frac1{1-t}\right).$
Since $(1-t)\log(1/(1-t))\le t$ and $t\ge 2^{-(4s+1)}$,
dividing by $t$ bounds the sum in~$(\ast)$ by
$
 \lambda\bigl(1+\log(1/t)\bigr)
 \le \lambda\bigl(1+(4s+1)\log 2\bigr)
 =O\!\left(\frac{b\,s\,24^s}{\log b}\right)=o(b).$
\end{proof}

\subsection{The ratio \texorpdfstring{$\IR(H_k)/\IW(H_k)$}{IR(Hk)/IRw(Hk)} in Theorem~\ref{thm:compare}}

\begin{proof}
Take $s,m,b$ from Section~\ref{sec:J-parameters}. Since $24<e^4$,
we have $s\,24^s=o(e^{4s})$. As $e^{4s}\le\log k\sim\log(b+1)$,
this gives $s\,24^s=o(\log(b+1))$, so Lemma~\ref{lem:weak-J}
applies with $b+1$ in place of $b$. Thus
\[
 \IR(H_k)=\Omega(k\,8^s),\qquad
 \IW(H_k)\le\IW(J(s,b+1))=O\bigl((k/m)24^s\bigr).
\]
By Stirling's formula,
$m=\Theta((256/27)^s/\sqrt s)\ge9^s$ for large $s$. Hence
\[
 \frac{\IR(H_k)}{\IW(H_k)}
 =\Omega(m/3^s)=\Omega(3^s)
 =\Omega\bigl((\log k)^{(\log 3)/4}\bigr)\geq \Omega\bigl((\log k)^{0.27}\bigr).
\]
\end{proof}

\section{Comparing weak induced and classical Ramsey numbers}\label{sec:classical-weak}
Our graph consists of disjoint complete bipartite graphs and one
vertex joining them. Deleting the new vertex leaves an induced
subgraph. This allows us to ignore the new vertex for the weak
lower bound. For the classical upper bound we first find many
disjoint bicliques of one color, then find a way to join them.

\subsection{Construction of $D_k$}\label{sec:biclique-parameters}
Write $mF$ for the disjoint union of $m$ copies of a graph $F$.
For sufficiently large $k$, put
\[
 r=\left\lfloor\log_2\frac{k}{128(\log k)^2}\right\rfloor,\qquad
 m=2^r,\qquad b=\left\lfloor\frac{k-1}{m}\right\rfloor-r.
\]
Start with $mK_{r,b}$. Enlarge the larger part of each of
$k-1-m(r+b)$ distinct components by one vertex, keeping the
components complete bipartite. Add a vertex $z$ and just one edge
from $z$ to the larger part of each component.
The resulting graph $D_k$ is connected and bipartite and has
$k$ vertices. It contains $mK_{r,b}$ as an induced subgraph.

We will use
\[
 \frac{k}{256(\log k)^2}<m\le\frac{k}{128(\log k)^2},
 \qquad r\le\log_2 k,\qquad
 bm\sim k,\qquad b=\Theta((\log k)^2).
\]
The last two estimates follow from $rm=o(k)$ and the choice of $b$.

\subsection{Lower bounds on $\IW(mK_{r,b})$ and $\IW(D_k)$}
\begin{lemma}\label{lem:lower}
For the parameters above and all sufficiently large $k$,
\[
 \IW(D_k)\ge\IW(mK_{r,b})>bm\,2^r/4.
\]
\end{lemma}

\begin{proof}
Call the $r$ vertices in the smaller part of each biclique its
centers. In a weak red copy, each of the $bm$ other vertices has
red edges to all centers of one component and to no other centers.
This last restriction saves us from having to guess the component
of each vertex.

Put $n=bm\,2^r/4$ and color the edges of an arbitrary $n$-vertex
graph independently red or blue with equal probability.
Fix a placement of the $rm$ centers. For a vertex $v$ outside
them, let $a$ count the components whose centers are all adjacent
to $v$ in the host. If $a=0$, the vertex cannot be used. Otherwise,
among the $ar$ edges to these groups of centers, exactly one group
must be entirely red and the others entirely blue. The probability
is at most
\[
 a\,2^{-ar}\le 2^{-r},
\]
since $a\le2^{a-1}$ and $r\ge1$. Edges to the remaining centers
can only impose further restrictions.

Different outside vertices use disjoint sets of edges. A union
bound over the two colors, the placements of the centers and the
sets of $bm$ outside vertices gives probability at most
\[
 2n^{rm}\binom{n}{bm}2^{-rbm}
 \le 2n^{rm}(e/4)^{bm}.
\]
Since $n\le k^2$,
\[
 rm\log n\le
 \frac{\log k}{\log 2}\frac{k}{128(\log k)^2}\,2\log k
 =\frac{k}{64\log 2}.
\]
As $bm\sim k$ and $1/(64\log 2)<\log(4/e)$, the probability tends
to zero. This proves the claim.
\end{proof}

\subsection{An upper bound on Ramsey number for disjoint copies of a graph}
\begin{lemma}\label{lem:upper}
For every graph $F$ and integer $\ell\ge1$,
$ \RR(\ell F)\le\RR(F)+(2\ell-2)|V(F)|.$
In particular, $\RR(6mK_{r,b+1})=O(k)$.
\end{lemma}

\begin{proof}
In a coloring of a complete graph of the indicated order, find and
delete a monochromatic copy of $F$ repeatedly. After $2\ell-2$
deletions at least $\RR(F)$ vertices remain, so we obtain $2\ell-1$
disjoint copies in total. At least $\ell$ have the same color.
For $1\le s\le t$ we have $\RR(K_{s,t})\le2^{s+1}t$
(see Yuval Wigderson's lecture notes~\cite[Theorem~5.3.1]{Wig}).
Here $r\le b+1$ for large $k$, so
$ \RR(6mK_{r,b+1})
 \le 2^{r+1}(b+1)+(12m-2)(r+b+1)=O(k),$
since $2^r=m$ and $m(r+b+1)\sim k$.
\end{proof}

\subsection{The ratio \texorpdfstring{$\IW(D_k)/\RR(D_k)$}{IRw(Dk)/R(Dk)} in Theorem~\ref{thm:compare}}
\begin{proof}
We first show that $\RR(D_k)\le\RR(6mK_{r,b+1})$.
Consider a red--blue coloring of the complete graph on
$\RR(6mK_{r,b+1})$ vertices, take $6m$ disjoint copies of
$K_{r,b+1}$ of one color, say red. Write $A_i$ and $B_i$ for the
smaller and larger parts of copy $i$. 

It suffices to find $m$ disjoint copies of $K_{r,b+1}$ in one color and a vertex
$z$ outside them with an edge of the same color to the larger part
of each copy. Indeed, keeping the chosen neighbor of $z$ in each
part, we can trim that part to size $b$ or $b+1$ as required.

Put $X=A_1\cup\cdots\cup A_{2m}$ and 
 $\mathcal B=\{B_{2m+1},\ldots,B_{6m}\}.$
If some $x\in X$ has a red neighbor in at least $m$ members of
$\mathcal B$, take $z=x$ and use the corresponding red copies.
Otherwise, fix any $z\in X$ and let $\mathcal B_z$ consist of
the members of $\mathcal B$ to which $z$ sends only blue edges.
Then $|\mathcal B_z|\ge 4m-(m-1)=3m+1$.

Choose a largest family of pairwise disjoint blue copies of
$K_{r,b+1}$ with smaller parts contained in $X\setminus\{z\}$
and larger parts in $\mathcal B_z$. Suppose this family has
$t<m$ members. Let $Y$ be the set of unused vertices of
$X\setminus\{z\}$ and let $\mathcal U$ consist of the unused
members of $\mathcal B_z$. Then
$ |Y|=(2m-t)r-1\ge 2r-1$ and 
 $|\mathcal U|=|\mathcal B_z|-t>2m.$
Each $x\in Y$ has a red neighbor in at most $m-1$ members of
$\mathcal U$, so it sends only blue edges to more than half of
them. Averaging over $\mathcal U$, we find a $B\in\mathcal U$
to which more than half of the vertices of $Y$ send only blue
edges. Since $|Y|\ge 2r-1$, we can choose $r$ such vertices.
Together with $B$ they form another blue $K_{r,b+1}$ disjoint
from the chosen copies, contradicting maximality. Thus we have at least $m$ disjoint blue copies, and $z$ is joined
in blue to every vertex in each of their larger parts.

Lemma~\ref{lem:upper} now gives $\RR(D_k)=O(k)$. By
Lemma~\ref{lem:lower}, $\IW(D_k)>bm\,2^r/4$. Since $bm\sim k$
and $2^r=m=\Theta(k/(\log k)^2)$, we obtain
\[
 \frac{\IW(D_k)}{\RR(D_k)}
 =\Omega\!\left(\frac{k}{(\log k)^2}\right).
\]
Decreasing the constant if necessary covers the finitely many
remaining values of $k$ in Theorem~\ref{thm:compare}.
\end{proof}

\Needspace{17\baselineskip}
\section{Simultaneous growth of both Ramsey ratios}\label{sec:concluding}

Both ratios in Theorem~\ref{thm:compare} can tend to infinity along
a single sequence of bipartite graphs. ChatGPT~6.3 Astra found the
following construction and bounds. For sufficiently large $k$, put
$
 s=\left\lfloor\frac{\log\log k}{7}\right\rfloor,~
 t=\lceil\log k\rceil,~ M=\binom{10s}{s},~
 L=k-10st,$ and $b=\left\lfloor\frac{L}{tM}\right\rfloor.$
Take $t$ disjoint sets $C_1,\ldots,C_t$ of $10s$ centers each.
For each $i\in[t]$ and each $9s$-set $S\subseteq C_i$, create a
class $V_{i,S}$ of $b$ new vertices, each with neighborhood exactly
$S$. There are $M$ classes per set of centers. Choose any $L-tMb$
of the $tM$ classes and add to each chosen $V_{i,S}$ one more
vertex with neighborhood $S$. There are no other edges.
The resulting graph $F_k$ has $10st+L=k$ vertices and $t$
components. It satisfies
\[
 \frac{\IR(F_k)}{\IW(F_k)}=\Omega\bigl((\log k)^{0.35}\bigr)
 \qquad\text{and}\qquad
 \frac{\IW(F_k)}{\RR(F_k)}=\Omega\bigl((\log k)^{0.52}\bigr).
\]

\makeatletter
\newcommand{\RamseyCitationPages}[1]{%
  \@ifundefined{ramsey@ids@#1}{}{%
    \begingroup
      \edef\ramsey@ids{\csname ramsey@ids@#1\endcsname}%
      \let\ramsey@lastpage\@empty
      \def\ramsey@unknownpage{0}%
      \textsuperscript{%
        \@for\ramsey@id:=\ramsey@ids\do{%
          \edef\ramsey@page{\getpagerefnumber{ramsey-citation-\ramsey@id}}%
          \ifx\ramsey@page\ramsey@unknownpage
          \else
            \ifx\ramsey@page\ramsey@lastpage
            \else
              \ifx\ramsey@lastpage\@empty
                \nobreakspace\textcolor{blue}{\ensuremath{\uparrow}}%
              \else
                ,\thinspace
              \fi
              \hyperlink{cite-use-\ramsey@id}{\ramsey@page}%
              \let\ramsey@lastpage\ramsey@page
            \fi
          \fi
        }%
      }%
    \endgroup
  }%
}
\makeatother

\begingroup
\let\chapter\section
\definecolor{ramsey-bib-link}{rgb}{.04,.07,.21}
\makeatletter
\def\Hy@colorlink#1{\begingroup\color{ramsey-bib-link}}
\makeatother

\endgroup


\begin{thebibliography}{99}
\setlength{\itemsep}{1pt plus 1pt minus 1pt}
\pdfbookmark[1]{References}{references}

\bibitem{ACFK}
B. Andrades, M. Campos, R. Filipe, and A. Kats,
\href{https://arxiv.org/abs/2611.06886}{Off-diagonal induced Ramsey numbers},
\href{https://arxiv.org/abs/2611.06886}{arXiv:2611.06886} (2026).\RamseyCitationPages{ACFK}

\bibitem{ACDFM}
L. Arag\~ao, M. Campos, G. Dahia, R. Filipe, and J. P. Marciano,
\href{https://arxiv.org/abs/2509.22629v2}{An exponential upper bound for induced Ramsey numbers},
\href{https://arxiv.org/abs/2509.22629v2}{arXiv:2509.22629v2} (2025).\RamseyCitationPages{ACDFM}

\bibitem{ChF}
D. Chacko and M. C. Francis,
\href{https://doi.org/10.37236/9110}{Representing graphs as the intersection of cographs and threshold graphs},
\emph{Electron. J. Combin.} \textbf{28} (2021), no.~3, Paper~3.11.
\href{https://doi.org/10.37236/9110}{doi:10.37236/9110}.\RamseyCitationPages{ChF}

\bibitem{CFS}
D. Conlon, J. Fox, and B. Sudakov,
\href{https://doi.org/10.1007/s00493-012-2710-3}{On two problems in graph Ramsey theory},
\emph{Combinatorica} \textbf{32} (2012), 513--535.\RamseyCitationPages{CFS}

\bibitem{Deuber}
W. Deuber, \href{https://www.bolyai.hu/files/kotetek_10_1975.pdf\#page=2}{Generalizations of Ramsey's theorem},
in \emph{Infinite and Finite Sets}, Colloq. Math. Soc. J\'anos Bolyai,
vol.~10, North-Holland, 1975, 323--332.\RamseyCitationPages{Deuber}

\bibitem{DFR}
A. Dudek, P. Frankl, and V. R\"odl, \href{https://doi.org/10.1016/j.dam.2010.09.005}{Some recent results on Ramsey-type
numbers}, \emph{Discrete Appl. Math.} \textbf{161} (2013), 1197--1202.\RamseyCitationPages{DFR}

\bibitem{Erdos47}
P. Erd\H{o}s, \href{https://doi.org/10.1090/S0002-9904-1947-08785-1}{Some remarks on the theory of graphs},
\emph{Bull. Amer. Math. Soc.} \textbf{53} (1947), 292--294.\RamseyCitationPages{Erdos47}

\bibitem{Erdos75}
P. Erd\H{o}s, \href{https://combinatorica.hu/~p_erdos/1975-33.pdf}{Problems and results on finite and infinite graphs},
in \emph{Recent Advances in Graph Theory}, Academia, Prague, 1975,
183--192.\RamseyCitationPages{Erdos75}

\bibitem{Erdos84}
P. Erd\H{o}s, \href{https://combinatorica.hu/~p_erdos/1984-11.pdf}{On some problems in graph theory, combinatorial analysis
and combinatorial number theory}, in \emph{Graph Theory and
Combinatorics}, Academic Press, 1984, 1--17.\RamseyCitationPages{Erdos84}

\bibitem{EHP}
P. Erd\H{o}s, A. Hajnal, and L. P\'osa, \href{https://emis.muni.cz/classics/Erdos/cit/31205123.htm}{Strong embeddings of graphs
into colored graphs}, in \emph{Infinite and Finite Sets},
Colloq. Math. Soc. J\'anos Bolyai, vol.~10, North-Holland, 1975, 585--595.\RamseyCitationPages{EHP}

\bibitem{ES}
P. Erd\H{o}s and G. Szekeres, \href{https://www.numdam.org/item/CM_1935__2__463_0/}{A combinatorial problem in geometry},
\emph{Compositio Math.} \textbf{2} (1935), 463--470.\RamseyCitationPages{ES}

\bibitem{FS}
J. Fox and B. Sudakov, \href{https://doi.org/10.1016/j.aim.2008.07.009}{Induced Ramsey-type theorems},
\emph{Adv. Math.} \textbf{219} (2008), 1771--1800.\RamseyCitationPages{FS}

\bibitem{GL}
I. Gorgol and T. \L uczak, \href{https://doi.org/10.1016/S0012-365X(01)00328-4}{On induced Ramsey numbers},
\emph{Discrete Math.} \textbf{251} (2002), 87--96.
\href{https://doi.org/10.1016/S0012-365X(01)00328-4}{doi:10.1016/S0012-365X(01)00328-4}.\RamseyCitationPages{GL}

\bibitem{HNR}
F. Harary, J. Ne\v{s}et\v{r}il, and V. R\"odl,
\href{https://kam.mff.cuni.cz/~nesetril/src/biblio.pdf\#page=13}{Generalized Ramsey theory for graphs. XIV. Induced Ramsey numbers},
in \emph{Graphs and Other Combinatorial Topics}, Teubner-Texte Math.,
vol.~59, Teubner, 1983, 90--100 (listed in the linked bibliography, item~284).\RamseyCitationPages{HNR}

\bibitem{HS}
Z. Hunter and B. Sudakov, \href{https://doi.org/10.1090/proc/17243}{Induced Ramsey problems for trees and graphs
with bounded treewidth}, \emph{Proc. Amer. Math. Soc.}
\textbf{153} (2025), 3677--3693.\RamseyCitationPages{HS}

\bibitem{KPR}
Y. Kohayakawa, H. J. Pr\"omel, and V. R\"odl,
\href{https://doi.org/10.1007/PL00009828}{Induced Ramsey numbers}, \emph{Combinatorica} \textbf{18} (1998), 373--404.\RamseyCitationPages{KPR}

\bibitem{KS}
A. V. Kostochka and N. Sheikh, \href{https://doi.org/10.1007/3-540-33700-8_10}{On the induced Ramsey number $\IR(P_3,H)$},
in \emph{Topics in Discrete Mathematics}, Algorithms Combin.,
vol.~26, Springer, 2006, 155--167.
\href{https://doi.org/10.1007/3-540-33700-8_10}{doi:10.1007/3-540-33700-8\_10}.\RamseyCitationPages{KS}

\bibitem{LR}
T. \L uczak and V. R\"odl, \href{https://doi.org/10.1006/jctb.1996.0025}{On induced Ramsey numbers for graphs with
bounded maximum degree}, \emph{J. Combin. Theory Ser.~B}
\textbf{66} (1996), 324--333.\RamseyCitationPages{LR}

\bibitem{Nenadov}
R. Nenadov, \href{https://arxiv.org/abs/2611.36811}{Erd\H{o}s--Szekeres bound for induced Ramsey numbers},
\href{https://arxiv.org/abs/2611.36811}{arXiv:2611.36811} (2026).\RamseyCitationPages{Nenadov}

\bibitem{R}
F. P. Ramsey, \href{https://doi.org/10.1112/plms/s2-30.1.264}{On a problem of formal logic},
\emph{Proc. London Math. Soc.} (2) \textbf{30} (1930), 264--286.\RamseyCitationPages{R}

\bibitem{Rodl}
V. R\"odl, \emph{\href{https://dml.cz/bitstream/handle/10338.dmlcz/105676/CommentatMathUnivCarol_017-1976-1_7.pdf\#page=12}{The Dimension of a Graph and Generalized Ramsey
Theorems}}, master's thesis, Charles University, Prague, 1973 (cited in the linked paper, reference~[10]).\RamseyCitationPages{Rodl}

\bibitem{Sauer}
N. Sauer, \href{https://doi.org/10.1016/0097-3165(72)90019-2}{On the density of families of sets},
\emph{J. Combin. Theory Ser.~A} \textbf{13} (1972), 145--147.\RamseyCitationPages{Sauer}

\bibitem{SS}
M. Schaefer and P. Shah, \href{https://combinatorialpress.com/ars-articles/volume-066-ars-articles/induced-graph-ramsey-theory/}{Induced graph Ramsey theory},
\emph{Ars Combin.} \textbf{66} (2003), 3--21.\RamseyCitationPages{SS}

\bibitem{Shelah}
S. Shelah, \href{https://doi.org/10.2140/pjm.1972.41.247}{A combinatorial problem; stability and order for models
and theories in infinitary languages}, \emph{Pacific J. Math.}
\textbf{41} (1972), 247--261.\RamseyCitationPages{Shelah}

\bibitem{WY}
X. Wang and G. Yu, \href{https://arxiv.org/abs/2612.26211}{The multicolour induced
size--Ramsey numbers of paths and even cycles},
\href{https://arxiv.org/abs/2612.26211}{arXiv:2612.26211} (2026).\RamseyCitationPages{WY}

\bibitem{Wig}
Y. Wigderson, \href{https://ywigderson.math.ethz.ch/math/static/RamseyTheory2024LectureNotes.pdf\#page=40}{Ramsey theory---lecture notes},
ETH Z\"urich, Spring 2024, Theorem~5.3.1, p.~39.\RamseyCitationPages{Wig}

\bibitem{Yang}
T. Yang, \href{https://arxiv.org/abs/2611.39808}{Hypergraph containers with deferred constraints},
\href{https://arxiv.org/abs/2611.39808}{arXiv:2611.39808} (2026).\RamseyCitationPages{Yang}

\bibitem{ZKM}
C. Zhong, M. Kashima, and Y. Mao, \href{https://arxiv.org/abs/2610.27478}{A solution to the
Kohayakawa--Pr\"omel--R\"odl conjecture},
\href{https://arxiv.org/abs/2610.27478}{arXiv:2610.27478} (2026).\RamseyCitationPages{ZKM}

\end{thebibliography}
\end{document}